\documentclass[11pt]{amsart}
\usepackage{amsopn}
\usepackage{amssymb, amscd}
\usepackage{multirow}
\usepackage{graphicx, graphics, epsfig}
\usepackage{faktor}
\usepackage{caption}
\usepackage{booktabs}
\usepackage{ textcomp }
\usepackage{hyperref}
\usepackage{xcolor}
\usepackage{comment}

\newcommand\restr[2]{{
		\left.\kern-\nulldelimiterspace 
		#1 
		\vphantom{\big|} 
		\right|_{#2} 
}}

\newcommand{\nc}{\newcommand}

\newcommand{\suchthat}{\;\ifnum\currentgrouptype=16 \middle\fi|\;}
\nc{\zg}{\mathfrak{z} } \nc{\ngo}{\mathfrak{n} } \nc{\kg}{\mathfrak{k} }  
\nc{\mg}{\mathfrak{m} } \nc{\bg}{\mathfrak{b} } \nc{\ggo}{\mathfrak{g} } \nc{\hgo}{\mathfrak{h} }
\nc{\ggob}{\overline{\mathfrak{g}} } \nc{\sog}{\mathfrak{so} }
\nc{\sug}{\mathfrak{su} } \nc{\spg}{\mathfrak{sp} } \nc{\slg}{\mathfrak{sl} }
\nc{\glg}{\mathfrak{gl} } \nc{\cg}{\mathfrak{c} } \nc{\rg}{\mathfrak{r} }
\nc{\hg}{\mathfrak{h} } \nc{\tg}{\mathfrak{t} } \nc{\ug}{\mathfrak{u} }
\nc{\dg}{\mathfrak{d} } \nc{\ag}{\mathfrak{a} } \nc{\pg}{\mathfrak{p} }
\nc{\sg}{\mathfrak{s} } \nc{\affg}{\mathfrak{aff} } \nc{\qg}{\mathfrak{q} }

\nc{\pca}{\mathcal{P}} \nc{\nca}{\mathcal{N}} \nc{\lca}{\mathcal{L}}
\nc{\oca}{\mathcal{O}} \nc{\mca}{\mathcal{M}} \nc{\tca}{\mathcal{T}}
\nc{\aca}{\mathcal{A}} \nc{\cca}{\mathcal{C}} \nc{\gca}{\mathcal{G}}
\nc{\sca}{\mathcal{S}} \nc{\hca}{\mathcal{H}} \nc{\bca}{\mathcal{B}}
\nc{\dca}{\mathcal{D}} \nc{\val}{\operatorname{val}}
\nc{\Spec}{Spec}

\nc{\vp}{\varphi} \nc{\ddt}{\frac{d}{dt}} \nc{\dds}{\frac{d}{ds}}
\nc{\dpar}{\frac{\partial}{\partial t}} \nc{\im}{\mathrm{i}}

\nc{\SO}{\mathrm{SO}} \nc{\Spe}{\mathrm{Sp}} \nc{\Sl}{\mathrm{SL}}
\nc{\SU}{\mathrm{SU}} \nc{\Or}{\mathrm{O}} \nc{\U}{\mathrm{U}} \nc{\Gl}{\mathrm{GL}}
\nc{\Se}{\mathrm{S}} \nc{\Cl}{\mathrm{Cl}} \nc{\Spein}{\mathrm{Spin}}
\nc{\Pin}{\mathrm{Pin}} \nc{\G}{\mathrm{GL}_n(\RR)} \nc{\g}{\mathfrak{gl}_n(\RR)}

\nc{\RR}{\mathbb{R}} \nc{\HH}{\mathbb{H}} \nc{\CC}{\mathbb{C}} \nc{\ZZ}{\mathbb{Z}}
\nc{\FF}{\mathbb{F}} \nc{\NN}{\mathbb{N}} \nc{\QQ}{\mathbb{Q}} \nc{\PP}{\mathbb{P}} \nc{\OO}{\mathbb{O}}

\nc{\vs}{\vspace{.2cm}} \nc{\vsp}{\vspace{1cm}} \nc{\ip}{\langle\cdot,\cdot\rangle}
\nc{\ipp}{(\cdot,\cdot)} \nc{\la}{\langle} \nc{\ra}{\rangle} \nc{\unm}{\tfrac{1}{2}}
\nc{\unc}{\tfrac{1}{4}} \nc{\und}{\tfrac{1}{16}} \nc{\no}{\vs\noindent}
\nc{\lam}{\Lambda^2(\RR^n)^*\otimes\RR^n} \nc{\tangz}{{\rm T}^{\rm Zar}}
\nc{\nor}{{\sf n}}  \nc{\mum}{/\!\!/} \nc{\kir}{/\!\!/\!\!/}
\nc{\Ri}{\tfrac{4\Ric_{\mu}}{||\mu||^2}} \nc{\ds}{\displaystyle}
\nc{\ben}{\begin{enumerate}} \nc{\een}{\end{enumerate}} \nc{\f}{\frac}
\nc{\lb}{[\cdot,\cdot]} \nc{\isn}{\tfrac{1}{||v||^2}}
\nc{\gkp}{(\ggo=\kg\oplus\pg,\ip)} \nc{\ukh}{(\ug=\kg\oplus\hg,\ip)}
\nc{\tgkp}{(\tilde{\ggo}=\kg\oplus\pg,\ip)}
\nc{\wt}{\widetilde} \nc{\mm}{M}
\nc{\iop}{\mathtt{i}} \nc{\jop}{\mathtt{j}}

\nc{\Hess}{\operatorname{Hess}} \nc{\ad}{\operatorname{ad}}
\nc{\Ad}{\operatorname{Ad}} \nc{\rank}{\operatorname{rank}}
\nc{\Irr}{\operatorname{Irr}} \nc{\End}{\operatorname{End}}
\nc{\Aut}{\operatorname{Aut}} \nc{\Inn}{\operatorname{Inn}}
\nc{\Aff}{\operatorname{Aff}} \nc{\aff}{\operatorname{aff}}
\nc{\Der}{\operatorname{Der}} \nc{\Ker}{\operatorname{Ker}}
\nc{\Iso}{\operatorname{Iso}} \nc{\Diff}{\operatorname{Diff}}
\nc{\Lie}{\operatorname{L}} \nc{\tr}{\operatorname{tr}} \nc{\dif}{\operatorname{d}}
\nc{\sen}{\operatorname{sen}} \nc{\modu}{\operatorname{mod}}
\nc{\CRic}{\operatorname{PP}} \nc{\Cric}{\operatorname{P}} \nc{\Ricci}{\operatorname{Ric}}
\nc{\sym}{\operatorname{sym}} \nc{\herm}{\operatorname{herm}} \nc{\symac}{\operatorname{sym^{ac}}}
\nc{\symc}{\operatorname{sym^{c}}} \nc{\scalar}{\operatorname{sc}}
\nc{\grad}{\operatorname{grad}} \nc{\ricci}{\operatorname{Rc}}
\nc{\Nor}{\operatorname{Norm}}  \nc{\ricc}{\operatorname{Rc^{c}}}
\nc{\Ricc}{\operatorname{Ric^{c}}} \nc{\ricac}{\operatorname{Rc^{ac}}}
\nc{\Ricac}{\operatorname{Ric^{ac}}} \nc{\Riem}{\operatorname{Rm}}
\nc{\riccig}{\operatorname{ric^{\gamma}}} \nc{\Rin}{\operatorname{M}}
\nc{\Le}{\operatorname{L}} \nc{\tang}{\operatorname{T}}
\nc{\level}{\operatorname{level}} \nc{\rad}{\operatorname{r}}
\nc{\abel}{\operatorname{ab}} \nc{\CH}{\operatorname{CH}} \nc{\Cone}{\operatorname{C}} \nc{\CCone}{\operatorname{CC}}
\nc{\mcc}{\operatorname{mcc}} \nc{\Adj}{\operatorname{Adj}}
\nc{\Order}{\operatorname{O}}  \nc{\inj}{\operatorname{inj}} \nc{\proy}{\operatorname{pr}}
\nc{\vol}{\operatorname{vol}} \nc{\Diag}{\operatorname{Dg}} \nc{\Diagg}{\operatorname{Diag}}
\nc{\Ima}{\operatorname{Im}} \nc{\Rea}{\operatorname{Re}}
\nc{\spann}{\operatorname{span}}
\nc{\id}{\operatorname{id}}

\DeclareMathOperator{\ev}{ev}

\newtheorem{thmx}{Theorem}

\newtheorem*{Mquestion}{Main question}
\theoremstyle{plain}
\newtheorem{theorem}{Theorem}[section]
\newtheorem{proposition}[theorem]{Proposition}
\newtheorem{corollary}[theorem]{Corollary}

\newtheorem{question}{Question}

\theoremstyle{definition}
\newtheorem{definition}[theorem]{Definition}

\theoremstyle{remark}
\newtheorem{remark}[theorem]{Remark}

\newtheorem{example}[theorem]{Example}

\title{Complete post-Lie algebra structures\\ for general $c$-step nilpotent Lie algebras}

\author{Jonas Der\'e} 
\address{KU Leuven Kulak, E. Sabbelaan 53, BE-8500 Kortrijk, Belgium}
\email{jonas.dere@kuleuven.be}

\author{Marcos Origlia}
\address{Universidad Nacional de C\'ordoba, 5000 C\'ordoba, Argentina}
\email{marcos.origlia@unc.edu.ar}

\thanks{Corresponding author: \href{mailto:jonas.dere@kuleuven.be}{Jonas Der\'e}. The first author is supported by a start-up grant of KU Leuven (grant number 3E210985). The second author is supported by CONICET (PIBAA grant number 28720210100001CO),
ANPCyT and SECyT-UNC (grant number PICT-2021-0628).} 

\begin{document}

\begin{abstract}
A simply transitive affine action $\rho: G \to \Aff(H)$ between connected Lie groups $G$ and $H$ induces a post-Lie algebra structure on the corresponding pair of Lie algebras $(\ggo,\hgo)$. As not every post-Lie algebra structure occurs in this way, the ones that do are called complete. In this paper, we characterize completeness in terms of the product itself for post-Lie algebra structures with $\hgo$ a nilpotent Lie algebra. This extends previous results concerning on the one hand only nilpotent Lie algebras $\ggo$ and on the other hand only Lie algebras $\hgo$ of nilpotency class at most two. The exact criterion characterizes completeness in terms of the determinant of an explicit map constructed from the right multiplication maps of the post-Lie algebra structure and the Lie bracket of $\hgo$, whose coefficients are given by Bernoulli numbers. We then apply this criterion to describe examples of complete post-Lie algebra structures. In particular, we complete the description in dimension $4$.
\end{abstract}  


\maketitle


\section{Introduction}

The question of whether every simply connected and connected solvable (hereinafter called $1$-connected) Lie group admits a simply transitive action on $\RR^n$ via affine transformations originates from the work of Milnor \cite{miln77-1}. After almost twenty years, a negative answer was given by Benoist in \cite{beno95-1}, who gave a $1$-connected nilpotent Lie group $G$ of dimension $11$ that does not admit a faithful linear representation of dimension $12$. Later, families of counterexamples in dimension $10$ were given by Burde and Grunewald in \cite{bg95-1}. Most work on these simply transitive affine actions has relied on their equivalence to complete left-symmetric structures, as shown in \cite{kim86-1}. Here, a left-symmetric structure is a vector space $V$ equipped with a (in general non-associative) product $\cdot$ such that $(x\cdot y) \cdot z - x \cdot (y \cdot z) = (y \cdot x) \cdot z - y \cdot (x \cdot z)$. In this case, the product induces a Lie algebra $\ggo$ on $V$ with the bracket $[x,y]_\ggo = x \cdot y - y \cdot x$. Completeness is then characterized by the fact that the right multiplication maps are nilpotent, see \cite{seg92-1}.

More generally, every simply transitive action $\rho: G \to \Aff(H) = H \rtimes \Aut(H)$ of $1$-connected Lie groups $G$ and $H$ induces a post-Lie algebra structure on the pair of Lie algebras $(\ggo,\hgo)$. The exact definition is given in Section \ref{sec:prel}, but similarly as a left-symmetric structure it is on-associative product relating both Lie brackets. The relation between simply transitive actions and post-Lie algebra structures has a long history in the literature. It was first established for $H$ abelian by Kim \cite{kim86-1}, as mentioned before, and then generalized to $G$ and $H$ nilpotent in \cite{bdd09-1}. Later, it was proved in full generality using the notion of post-Lie groups in \cite{bgst24-1} and independently for solvable $G$ only by the current authors in \cite{DerOri25}. In this paper, we present a short and elementary proof of this fact in a few lines.

Note that post-Lie algebras have appeared before in the literature in a variety of contexts. They were originally introduced by Vallette in \cite{vall7} in the context of operad theory and Koszul duality. They also arise in connection with the classical Yang-Baxter equation, see \cite{bgn10-1,bgst24-1} and references therein. Finally, post-Lie algebra structures (from now on PLAS) play an important role in numerical integration on homogeneous spaces \cite{mkhl13-1} and are closely related to Hopf algebras \cite{eflmmk15-1}.  

However, not every PLAS on the pair $(\ggo,\hgo)$ can be integrated to a simply transitive action $\rho: G \to \Aff(H)$, and the ones that do are historically called complete. In the literature, there has been considerable interest in describing complete PLAS from the multiplication map only. This started with the work of Kim \cite{kim86-1} for $\hgo$ abelian, later continued by Segal in an algebraic way in \cite{seg92-1} to the condition that right multiplication $R_y$ maps associated to the product are nilpotent. Later, the case of $\ggo$ and $\hgo$ nilpotent was treated in \cite{bdd09-1}, where the authors showed that completeness is equivalent to the left multiplication maps being nilpotent. For $\ggo$ nilpotent and $\hgo$ abelian, it follows from \cite{seg92-1} that these notions are indeed equivalent. Finally, the case of $\ggo$ solvable and $\hgo$ $2$-step nilpotent was treated in \cite{DerOri25}, by showing that completeness is characterized by the fact that $R_y - \frac{1}{2} \ad^\hgo_y$ is nilpotent. 

In this paper, we will fully characterize complete PLAS for general nilpotent Lie algebras $\hgo$. It is well-known that in this case $\ggo$ must be solvable, as every linear Lie group homeomorphic to $\RR^n$ has to be. If $\hgo$ is
$c$-step nilpotent, consider the maps
\[
\mu_y(x)=x+R_y(x)+
\sum_{l=1}^{c-1}\frac{B_l}{l!}[y^l,x]_\hgo,
\]
where the coefficients $B_l$ are the so-called Bernoulli numbers. More details on these numbers and a list of them can be found in Section \ref{sec:complete}. Our main result shows that completeness can be characterized in terms of the determinants of these maps $\mu_y$. 
\begin{thmx}
\label{maintheorem}
Let $\cdot$ be a PLAS on the pair $(\ggo,\hgo)$ with $\hgo$ $c$-step nilpotent. The corresponding action is simply transitive if and only if $\det(\mu_y) = 1$ for all $y \in V$.
\end{thmx}

The starting point is the family of evaluation maps associated with the NIL-affine action. The differentials of these maps are given by the maps $\mu_y$, and in Section \ref{sec:complete} we show that simple transitivity can be detected by
the invertibility of these differentials $\mu_y$. Using the Baker--Campbell--Hausdorff formula we demonstrate how the Bernoulli numbers appear in this expression. Note that the nilpotency class of $\hgo$ is reflected in higher powers of $\ad_y^\hgo$, but the formula remains finite and explicit to check. However, as detecting whether the determinant of these maps is non-zero is in general an NP-hard problem, we further simplify the condition to check whether the determinants are equal to $1$. For this, we relate a post-Lie algebra to its complexification, and show that this preserves completeness.

Finally, we show how Theorem \ref{maintheorem} reduces to the already known cases at the end of Section \ref{sec:complex}. The main observation is that up to nilpotency class two, the map $\mu_y-\id=R_y-\frac12\ad_y^\hgo$ depends linearly on $y$. However, starting at step three, the additional Bernoulli terms make $\mu_y-\id$ nonlinear in $y$, leading to a determinant computation which we illustrate with several examples in Section \ref{sec:examples}.  In this section we also show that the criterion is effective, thus answering \cite[Question 1]{DerOri21}. For a given post-Lie algebra structure, completeness is indeed decidable by a finite computation, and the tables in Section \ref{sec:examples} are obtained in this way. Finally, we present some open questions raised by the results in this paper.

\section{Preliminaries}
\label{sec:prel}

\paragraph{\textbf{PLAS}} A \textbf{post-Lie algebra structure} on a pair of Lie algebras $(\ggo,\hgo)$ is a non-associative product relating the two Lie brackets.

\begin{definition}
	\label{def_PLAS}
	Let $\ggo=(V,[\cdot,\cdot]_\ggo)$ and $\hgo=(V, [\cdot,\cdot]_\hgo)$  be two Lie algebras on the same underlying vector space $V$ over any field $F$. A \emph{post-Lie algebra structure} (abbreviated as PLAS) on the pair $(\ggo,\hgo)$ is a bilinear product $$\cdot: V \times V \to V$$ satisfying the following identities:  
	\begin{enumerate}
		\item $x \cdot y - y \cdot x= [x, y]_\ggo - [x, y]_\hgo$
		\item $[x, y]_\ggo \cdot z =  x \cdot (y \cdot z) - y \cdot (x \cdot z)$,
		\item $x \cdot [y, z]_\hgo = [x \cdot y, z]_\hgo + [y, x \cdot z]_\hgo$
	\end{enumerate}
	for all $x, y, z \in V$.
\end{definition}
\noindent In the special case where $[x,y]_\hgo=0$ for all $x,y\in V$, a post-Lie algebra structure on $(\ggo,\hgo)$ is precisely a left-symmetric algebra structure on $\ggo$.

Although the Lie algebras associated with Lie groups are always over the field $F = \RR$, it will be important to consider post-Lie algebra structures over general fields. Note that if $F \subset E$ is a field extension, then we can extend the Lie brackets $[\cdot,\cdot]_\ggo$ and $[\cdot,\cdot]_\hgo$ to Lie brackets on $V^E = V \otimes_F E$ to find Lie algebras $\ggo^E$ and $\hgo^E$ over $E$. Similarly, one can extend the bilinear product $\cdot$, and as the identities of the definition are multilinear, this extension forms a post-Lie algebra structure on the pair $(\ggo^E,\hgo^E)$. In particular, this will be applied to the field extension $\RR \subset \CC$ in Section \ref{sec:complex}. By abuse of notation, the extensions of the Lie brackets will be denoted by the same symbols, where the vector space then makes clear over which field we are working.

We denote by $L_x: V \to V$ and $R_y: V \to V$ with $x, y \in V$ the left and right multiplication operators of the algebra $(V,\cdot)$, respectively. From the definition above, we immediately get that condition (3) is equivalent to $L_x$ being a derivation of the Lie algebra $\hgo$ for every $x \in V$, where condition (2) then corresponds to the map $L: \ggo \to \Der(\hgo)$ being a Lie algebra morphism. Condition (1) is equivalent to the map 
\begin{align*}
\varphi: V &\to V \rtimes \glg(V)\\ x &\mapsto (x,L_x) 
\end{align*} being a morphism of Lie algebras $\varphi: \ggo \to \aff(\hgo)$, which is automatically injective. So PLAS on a pair $(\ggo,\hgo)$ are in one-to-one correspondence to subalgebras $\tilde{\ggo} \subset \aff(\hgo)$ such that the projection $\tilde{\ggo} \to V$ on the first component induces an isomorphism between $\tilde{\ggo}$ and $\ggo$, which is also presented in more detail in \cite[Proposition 2.12.]{bdv12-1}.

\medskip

\paragraph{\textbf{Simply transitive actions}}
An affine action $G\curvearrowright H$ from a Lie group $G$ on a Lie group $H$ is a smooth action $\rho: G\to \Aff(H)$. If $H$ is a $1$-connected nilpotent Lie group, then the action is called NIL-affine. The action is simply transitive if for every $x,y\in H$ there exists a unique element $g\in G$ such that $\rho_g(x)=y$. 

In \cite{bgst24-1} the notion of a post-Lie group is introduced, which is equivalent to simply transitive actions. Indeed, a post-Lie group is defined as a manifold $M$ with two group multiplications forming Lie groups $G$ and $H$ and a Lie group morphism $\alpha: G \to \Aut(H)$ such that
\begin{align*}
\rho: G &\to \Aff(H) \\ x &\mapsto (x,\alpha(x)) 
\end{align*} forms a morphism. Given this interpretation, it is immediate that post-Lie groups are equivalent to Lie subgroups $\tilde{G} \subset \Aff(H)$ such that the projection on the first component $\tilde{G} \to M$ forms an isomorphism between $\tilde{G}$ and $G$, or thus such that $\tilde{G}$ acts simply transitively on $H$. The proof is identical to \cite[Proposition 2.12.]{bdv12-1} but then for the case of (Lie) groups.

This immediately shows that every simply transitive action leads to a post-Lie algebra structure by taking derivatives. Indeed, the derivative of $\alpha$ gives us a map $L: \ggo \to \Der(\hgo)$ which is a Lie algebra morphism, so that the corresponding multiplication satisfies conditions (2) and (3). Moreover, the derivative of $\rho$ is equal to a morphism of the form $x \mapsto (x,L(x))$ as above, and thus it also satisfies condition (1). This insight avoids the computations of \cite[Section 4]{bgst24-1} to show this correspondence, and gives a simplified proof of the statement in \cite{DerOri25} which uses the algebraic hull. 

\begin{theorem}
Every simply transitive action $\rho: G \to \Aff(H)$ between connected Lie groups $G$ and $H$ induces a PLAS on a pair $(\tilde{\ggo},\hgo)$ with $\tilde{\ggo}$ isomorphic to $\ggo$.
\end{theorem}

In order to compute the PLAS from the simply transitive action given by a general map $\rho: G \to \Aff(H)$ not necessarily equal to the identity on the first component, we take the derivative $\varphi: \ggo \to \aff(\hgo)$. If we write $$\varphi(x) = (t(x),D(x)) \in \hgo \rtimes \Der(\hgo),$$ then the multiplication $L: V \to \Der(\hgo)$ is given by 
\begin{equation}\label{eq:L}
L(x) = D(t^{-1}(x)). 
\end{equation}
Note that $t$ will indeed always be a bijection as noted before. This exactly corresponds to the previous formulas above by identifying the underlying vector space of $\ggo$ with $\hgo$ under the projection on the first component. This point of view will be important for the concrete computations throughout Section \ref{sec:examples}.

\medskip

\paragraph{\textbf{Complete PLAS}}

As explained before, every simply transitive action $\rho: G \to \Aff(H)$ induces a PLAS. On the other hand, it is known that not every PLAS on $(\ggo,\hgo)$ determines a simply transitive affine action $\rho: G\to \Aff(H)$. The easiest example is given by the abelian algebras $\ggo$ and $\hgo$ on a one-dimensional vector space spanned by a vector $e_1$, and the product defined as $e_1 \cdot e_1 = e_1$, which corresponds to the action $\RR \to \Aff(\RR)$ given by $\rho(x)(y) = e^x (y+1) - 1$. 

\begin{definition}
A PLAS is called \textbf{complete} if the corresponding action $\rho: G \to \Aff(H)$ is simply transitive, where $G$ and $H$ are the corresponding $1$-connected Lie groups of the Lie algebras $\ggo$ and $\hgo$.
\end{definition}

\noindent In contrast to previous definitions of completeness, this one does not depend on properties of the pair of Lie algebras $(\ggo,\hgo)$.

This raises the following natural question:

\begin{Mquestion}
\label{generalquestion}
Given a post-Lie algebra structure $\cdot$ on a pair of Lie algebras $(\ggo,\hgo)$, when is it complete, i.e.~under which necessary and sufficient conditions does it integrate to a simply transitive action between the corresponding $1$-connected Lie groups $G$ and $H$?
\end{Mquestion}
Here, $\hgo$ corresponds to a unique $1$-connected Lie group $H$, and $\ggo$ is a subalgebra of $\aff(\hgo)$. After integration, we always find an action of a $1$-connected Lie group $G \curvearrowright H$ via affine transformations, and the question is determining when this action is simply transitive. 

\section{Characterizing simply transitive actions}
\label{sec:complete}
In this section, we first work for general morphisms $\varphi: \ggo \to \aff(\hgo)$, which we write as \[x\longmapsto (t(x), D(x)). \] In particular, if $\hgo$ is nilpotent, this corresponds to a NIL-affine action $\rho:G\to\Aff(H)$ of the corresponding $1$-connected Lie groups $G$ and $H$. In this section, we determine when this NIL-affine action is simply transitive in terms of the PLAS. In the final result, we interpret this for the special case of a PLAS, where the map $t$ is the identity and $D$ is the left multiplication. 

\subsection{Evaluation map}


Let $\rho:G  \to \Aff(H)$ be an affine action and write
\[
\rho(g)=\bigl(s(g),\alpha(g)\bigr)\in H\rtimes\Aut(H),
\]
where $s:G\to H$ is the translational component and
$\alpha:G\to\Aut(H)$ is the automorphism component. For simplicity, we will sometimes write $\alpha(g) = \alpha_g$. As $\rho$ is a group morphism, the map $s$ satisfies the cocycle condition $s(gh)=s(g)\alpha_g \left( s(h)\right)$. At the Lie algebra level, we retain the notation
$t=d_es:\ggo\to\hgo$ for the differential of $s$ at the identity.

For each $x\in H$, define the evaluation map by
\[
\ev_x:G\longrightarrow H,
\qquad
\ev_x(g):=\rho(g)(x)=s(g)\,\alpha_g (x),
\]
where multiplication is given by the product in $H$. The action is simply
transitive if and only if $\ev_y$ is bijective for every $y\in H$. Since
$\ev_y(e)=y$, its differential at the identity is a linear map
\[
\mu_y:=d_e\ev_y:\ggo\longrightarrow T_yH.
\]
The maps $\mu_y$ allow us to characterize simply transitive actions, generalizing the
abelian case discussed in \cite[Section 1]{kim86-1}.

\begin{theorem}\label{mu_x bijective}
	An affine action $\rho: G \to \Aff(H)$ with $G$ and $H$ $1$-connected is simply transitive if and only if $\mu_y: \ggo \to T_y H$ is bijective for every $y \in H$.
\end{theorem}

\noindent Note that the proof below does not use any properties of the real numbers, and in particular also works for complex Lie groups $G^\CC$ and $H^\CC$. 

\begin{proof}
If the action is simply transitive, then every evaluation map $\ev_y$ is a diffeomorphism. In particular, this implies that the evaluation map around $e \in G$ is a local diffeomorphism, and thus the derivative must be bijective, giving the first direction.

For the other direction, assume that every $\mu_y$ is a bijection, and in particular the dimensions of the Lie groups are the same. Note that \[\ev_{y}(gh) = \rho_{gh}(y) =  \rho_g( \rho_h(y)) = \rho_g(\ev_y(h))\] and thus also $d_g \ev_y$ is a bijection for every $g \in G$. In particular, the map $\ev_y$ is a local diffeomorphism, and hence its image, which is the orbit containing $y \in H$, is open in $H$. As this holds for every orbit, the orbits are open and closed, and hence as $H$ is connected there is only one orbit. We conclude that $\ev_y$ is surjective for every $y \in H$, or thus that the action is transitive.

Moreover, the bijectivity of $\mu_y$ implies that the stabilizer $G_y$ is discrete for every $y \in H$. Hence $H$ is diffeomorphic to $G/G_y$ and the quotient map $G\to G/G_y$ is a covering map. Since both $G$ and $H$ are $1$-connected, this covering is trivial, and therefore $G_y=\{e\}$. Thus, the action is free and transitive, and hence simply transitive.
\end{proof}

\noindent Hence, in order to determine whether an action is simply transitive, we compute the maps $\mu_y$ in the next section.

\subsection{Determining $\mu_y$}
In this section, the notation for a nested Lie bracket $$\displaystyle[ x^{r_1} y^{s_1} \dotsm x^{r_n} y^{s_n} ] = [ \underbrace{x,[x,\dotsm[x}_{r_1} ,[ \underbrace{y,[y,\dotsm[y}_{s_1} ,\,\dotsm\, [ \underbrace{x,[x,\dotsm[x}_{r_n} ,[ \underbrace{y,[y,\dotsm y}_{s_n} ]]\dotsm]]$$ will be used, and we call $\displaystyle \sum_{i=1}^n r_i + s_i$ the length of the bracket, whereas $\displaystyle\sum_{i=1}^n r_i$ is called the $x$-degree of the bracket (and similarly for the $y$-degree). Note that elements of length $\geq 2$ with $x$-degree or $y$-degree $0$ are themselves zero. 

The Baker-Campbell-Hausdorff formula describes the relation between the product on the Lie group $H$ and the Lie bracket on $\hgo$, namely
\begin{align} \label{eq:BCH} \exp(x) \exp(y) &= \exp\left(\sum_{n=1}^{\infty} \frac{(-1)^{n+1}}{n} \sum_{r_i + s_i > 0 } \frac{[x^{r_1} y^{s_1} \cdots x^{r_n} y^{s_n}]}{\sum_{i=1}^{n} (r_i + s_i) \cdot \prod_{i=1}^{n} r_i! s_i!}\right), \end{align}
for all sufficiently small $x,y \in \hgo$. From now on the Lie group $H$ is assumed to be nilpotent, and in particular, the sum on the right hand side of equation (\ref{eq:BCH}) is finite. For our purposes, we will rewrite the right hand side as a linear combination $q_{k,l}(x,y)$ of nested Lie brackets of a certain $x$-degree $k$ and $y$-degree $l$, so 
\begin{align} \label{BCH2} \exp(x) \exp(y) &= \exp\left(x+y + \sum_{k=1}^{c-1}  \sum_{l=1}^{c-1} q_{k,l}(x,y) \right).\end{align}
Explicit expressions for the terms $q_{k,l}(x,y)$ quickly become complicated as $k+l$ increases, even for certain specific cases. It is known that $q_{1,1}(x,y) = \frac{1}{2} [x,y]$, $q_{1,2}(x,y) = \frac{1}{12} [y^2,x] = \frac{1}{12} [y,[y,x]]$ and $q_{2,1}(x,y) = \frac{1}{12} [x^2,y] = \frac{1}{12} [x,[x,y]] $. More generally, the term $q_{1,l}$ is always of the form $a_l [y^{l},x]$ with $a_l \in \QQ$.

As $H$ is also $1$-connected, the exponential map $\hgo \to H$ is a bijection, and hence we can identify $H$ with $(\hgo, \ast)$, where $\ast$ is defined by BCH. In particular, the exponential map is equal to the identity under this identification, and every tangent space $T_yH$ is canonically identified with $\hgo$. This will be convenient for the computations below to avoid numerous exponential maps.

    In order to compute $\mu_y$ for the subalgebra $\varphi(\ggo) \subset \aff(\hgo)$, we first start in the special case when $\ggo = \aff(\hgo)$. 
    \begin{proposition}\label{mu_y computation}
The linear map $\tilde{\mu}_y: \aff(\hgo) \to \hgo$ is given by
\begin{align*}
\tilde{\mu}_y (x,D) =  D(y)+ x + \sum_{l=1}^{c-1} a_l [y^{l},x].
\end{align*}
\end{proposition}

\begin{proof}
The argument follows a direct computation using the explicit formula for $\ast$.

Consider first $(x,0)\in\aff(\hgo)$ and take the curve $\beta(t)=(tx,\id)\in \aff(H)$. As $\beta'(0)=(x,0)$, we find that $$\tilde{\mu}_y(x,0)=\frac{d}{dt}\left(\ev_y\circ\beta(t)\right)|_{t=0}=\frac{d}{dt}\left((tx)*y\right)|_{t=0}$$ By using equation (\ref{BCH2}), we thus get that $$(tx) \ast y = tx+y + \sum_{k=1}^{c-1}  \sum_{l=1}^{c-1} q_{k,l}(tx,y) = tx + y +\sum_{k=1}^{c-1}  \sum_{l=1}^{c-1} t^{k} q_{k,l}(x,y).$$ By computing the derivative and evaluating in $0$, we get that $$\tilde{\mu}_y(x,0) = x + \sum_{l=1}^{c-1} q_{1,l}(x,y) = x + \sum_{l=1}^{c-1} a_l [y^{l},x].$$

On the other hand, consider $(0,D)\in\aff(\hgo)$ and take the curve $\beta(t) = (0,\exp(tD))$. Since $\beta'(0)=(0,D)$, it holds that $$\tilde{\mu}_y(0,D)=\frac{d}{dt}\left(\ev_y\circ\beta(t)\right)|_{t=0}=\frac{d}{dt}\left( \exp(tD)(y) \right)|_{t=0}= D(y).$$

Combining both computations leads to 
\[  \tilde{\mu}_y(x,D) = \tilde{\mu}_y(x,0) + \tilde{\mu}_y(0,D) = D(y) + x + \sum_{l=1}^{c-1} a_l [y^{l},x].
\]\end{proof}

Now we apply the previous result for a NIL-affine action, given on the Lie algebra as a morphism $\varphi: \ggo \to \aff(\hgo)$ with corresponding linear maps $t: \ggo \to \hgo$ and $D: \ggo \to \Der(\hgo)$.
\begin{corollary}
\label{cor:mu}
The NIL-affine action induced by $\varphi$ is simply transitive if and only if for every $y \in \hgo$ the map $$\mu_y: x \mapsto D(x)(y)+ t(x) + \sum_{l=1}^{c-1} a_l [y^{l},t(x)]$$ is bijective.
\end{corollary}

\begin{proof}
For every $y \in H$, let $\mu^\ggo_y: \ggo \to \hgo$ and $\mu^{\aff(\hgo)}_y:\aff(\hgo) \to \hgo$ denote the derivatives of the evaluation map. It is clear that $\mu^\ggo_y = \mu^{\aff(\hgo)}_y \circ \varphi$ by taking the natural derivatives, and Proposition \ref{mu_y computation} gives an explicit formula for $\mu_y^{\aff(\hgo)}$, and thus $$\mu^\ggo_y(x) = D(x)(y)+ t(x) + \sum_{l=1}^{c-1} a_l [y^{l},t(x)].$$ Combining this with Theorem \ref{mu_x bijective} leads to the statement.
\end{proof}

In the next section, we give methods to check whether this map $\mu_y$ is a bijection or not.

\subsection{Bernoulli numbers}
In order to determine the coefficients $a_l$, we first introduce the Bernoulli numbers $B_l$. They are defined as the rational numbers $B_l \in \QQ$ that satisfy the equalities  \begin{align} \label{eq:bern} \sum_{k=0}^{m}\binom {m+1} k B_k &= \delta_{m, 0} \end{align} for all $m \in \NN\cup \{0\}$. Note that each new equation adds exactly one extra number $B_m$ to the sequence, allowing them to be computed inductively.


 Alternatively, the Bernoulli numbers can be defined via their generating function:
 \begin{equation}
 \frac{t}{e^t - 1} = \sum_{n=0}^{\infty} B_n \frac{t^n}{n!}
 \end{equation}
 \noindent Note that this definition corresponds to the so-called Bernoulli numbers, where $B_1 = -1/2$. According to this convention, all odd-indexed numbers after $B_1$ are equal to zero, so $B_3 = B_5 = \dots = 0$. Table \ref{tab:bernoulli-numbers} presents the values from $n=0$ to $n=10$:

\begin{table}[ht] \centering \begin{tabular}{c|ccccccccccc} \toprule $n$ & $0$ & $1$ & $2$ & $3$ & $4$ & $5$ & $6$ & $7$ & $8$ & $9$ & $10$ \\ \midrule $B_n$ & $1$ & $-\frac12$ & $\frac16$ & $0$ & $-\frac1{30}$ & $0$ & $\frac1{42}$ & $0$ & $-\frac1{30}$ & $0$ & $\frac5{66}$ \\ \bottomrule \end{tabular} \caption{The Bernoulli numbers $B_n$ for $0\leq n\leq10$.} \label{tab:bernoulli-numbers} \end{table}


\begin{proposition}
The coefficients $a_l$ for $l \in \NN$ are equal to $a_l = \frac{B_l}{l!}$, where the $B_l$ are defined by \eqref{eq:bern}.
\end{proposition}

\begin{proof}
Note that the coefficients of the BCH formula are universal, so in order to compute $a_l$, it suffices to do so for one Lie algebra. In particular, a filiform Lie algebra will be convenient to compute the coefficients, as there all brackets not of the form $[y^{l},x]$ will be zero.

Let $\RR\ltimes_M\RR^n$, with a basis $\{e_0,e_1,\dots,e_{n}\}$ such that the only non-zero brackets are $[e_0,e_i]=Me_i=e_{i+1}$ for $i=1,\dots,n-1$ and $M(e_n)=0$. Note that $\RR\ltimes_M\RR^n$ is isomorphic to the subalgebra $$\ggo = \left\{\left(\begin{array}{ccc|c}
 && & \\
   &aM&  & v \\
   && &\\\hline
    &0& &0 
\end{array}\right): a \in \RR, v\in\RR^n\right\}\subset \glg_{n+1}$$ via the map $i: \RR\ltimes_M\RR^n \to \ggo$ with $$
   i(ae_0,v) = \left(\begin{array}{ccc|c}
 && & \\
   &aM&  & v \\
   && &\\\hline
    &0& &0 
\end{array}\right).$$
Write $x = i(e_1)$ and $y = i(e_0)$ in order to compute the BCH formula. Now the exponential map corresponds to the matrix exponential map, in particular we have $$ \exp(x)=\left(\begin{array}{ccc|c}
 && & \\
   &I&  & e_1 \\
   && &\\\hline
    &0& &1
\end{array}\right), \exp(y)=\left(\begin{array}{ccc|c}
 && & \\
   &\exp(M)&  & 0 \\
   && &\\\hline
    &0& &1 
\end{array}\right).$$
A direct computation shows that $$\log(\exp x \exp y)=\left(\begin{array}{ccc|c}
 && & \\
   &M&  & Be_1 \\
   && &\\\hline
    &0& &0 
\end{array}\right) = i(e_0,B(e_1))$$ where $B = \displaystyle\sum_{k=1}^n\frac{(-1)^{k-1}}{k}(\exp(M) - I)^{k-1} \in \RR^{n \times n}$. In particular $Be_1 = e_1 + \displaystyle \sum_{l=1}^{n-1} a_l e_{l+1}$ by the Baker-Campbell-Hausdorff formula in equation (\ref{eq:BCH}).

In order to compute $B$, we note that it satisfies the equation $$ (\exp(M)-I)  B =M.$$ Note that this equation does not determine $B(e_1)$ completely, but it does so up to the subspace $\ker( \exp(M)-I) = \RR e_n$, but that suffices to determine the coefficients $a_l$. As $M$ is a nilpotent matrix, more precisely because $M^n = 0$, we have that $\exp(M) = \displaystyle \sum_{i=0}^{n-1} \frac{M^i}{i!},$ and thus the previous equation becomes \begin{align}\label{eqforB} \displaystyle \sum_{i=1}^{n-1} \frac{M^i}{i!} B = M.\end{align} 

We claim that $\hat B = \displaystyle \sum_{l=0}^{n-1}B_l \frac{M^l}{l!}$ satisfies the equation above. Indeed, a short computation  
\begin{align*}
\sum_{i=1}^{n-1} \sum_{l=0}^{n-1} \frac{B_l M^{i+l} }{i! l!} = \sum_{k=1}^{n-1} \sum_{l=0}^{k-1} \frac{B_l M^k}{(k-l)!l! } = \sum_{k=1}^{n-1} \frac{M^k}{k!} \sum_{l=0}^{k-1}\binom {k} l B_l  = \sum_{k=1}^{n-1} \frac{M^k}{k!} \delta_{k-1,0} = M,
\end{align*}
shows that $\hat B = \displaystyle \sum_{l=0}^{n-1} B_l\frac{M^l}{l!}$ is indeed a solution. 

In particular $$\hat B(e_1) = \sum_{l=0}^{n-1} B_l\frac{M^l}{l!}(e_1) =  \sum_{l=0}^{n-1} \frac{ B_l}{l!} e_{l+1} .$$ The same holds for $B(e_1)$ up to some scalar multiple of $e_n$, but in particular it holds that $a_l = \frac{B_l}{l!}$ for all $l \in \{1, \ldots , n-2\}$. However, as $n$ was arbitrary, it in fact holds for all $l \in \NN$.
\end{proof}

\begin{remark} Recall the equivalent definition of the Bernoulli numbers as coefficients in the power series 
$\frac{t}{\exp(t)-1}= \displaystyle \sum_{k=0}^\infty B_k\frac{t^k}{k!}$, which has a radius of convergence of $2 \pi$. So in particular, for all invertible matrices $A$ with eigenvalues $\lambda$ satisfying $\vert \lambda \vert < 2 \pi$, it also holds that $$\displaystyle \sum_{k=0}^\infty  B_k \frac{A^k}{k!} = \frac{A}{\exp{A} - I}.$$ By taking a limit of invertible matrices converging to the matrix $M$, we thus find indeed that $$\left(\exp{M} - I\right) \sum_{k=0} B_k \frac{M^k}{k!}  = M,$$ or thus an alternative method to prove the previous statement.
\end{remark}
By combining all the previous, we immediately find the following characterization of complete PLAS:

\begin{theorem}
\label{thm:bijection}
The NIL-affine action $\rho: G \to \Aff(H)$ corresponding to a PLAS $\cdot$ on the pair $(\ggo,\hgo)$ is simply transitive if and only if for every $y \in V$ the map $$\mu_y: x \mapsto x + R_y(x)+ \sum_{l=1}^{c-1} \frac{B_l}{l!} (\ad_y^\hgo)^l(x)$$ is a bijection.
\end{theorem}

\begin{proof}
In this case, the map $t$ is the identity, and moreover $D(x)(y) = L_x(y) =  x \cdot y = R_y(x)$.
\end{proof}

For $2$-step nilpotent the map becomes $\id + R_y - \frac12 \ad_y^\hgo$. For $3$-step nilpotent the condition becomes $$\mu_y: x \mapsto x + R_y(x) - \frac12 \ad_y^\hgo(x) + \frac{1}{12}(\ad_y^\hgo)^2(x)$$ is a bijection.

\begin{corollary}
Let $c\ge3$ be odd, then the expression for the map $\mu_y$ in the completeness criterion is the same when $\hgo$ is $c$-step nilpotent as when it is $(c+1)$-step nilpotent.
\end{corollary}

\begin{proof}
Passing from nilpotency step $c$ to step $c+1$ adds to the sum only the term
$\frac{B_c}{c!}(\ad_y^\hgo)^c$, and $B_c=0$ because $c$ is odd and $c\ge3$.
\end{proof}

\noindent This phenomenon is illustrated by the five-dimensional examples of Section~\ref{sec:examples}. Although $\hgo$ is $4$-step nilpotent, the criterion has the same expression as in the $3$-step nilpotent case.



\section{Completeness of Post-Lie algebra structures}
\label{sec:complex}
Theorem \ref{thm:bijection} gives a characterization of simply transitive actions in terms of the corresponding PLAS via the map $\mu_y$. To check whether the map $\mu_y$ is a bijection, we can compute its determinant $\det(\mu_y)$ for every $y \in V$ and check whether it can be zero over the real numbers. The determinant map $\det_\mu: V \to \RR$ defined as $\det_\mu(y) = \det(\mu_y)$ is a polynomial in the coordinates of the vector space by looking at the concrete expression above. However, checking whether a multivariate polynomial over the real numbers has a zero is NP-hard, already for polynomials of degree $4$, see \cite[Section 6]{bss90-1}. 

In this section we show that if $\det_\mu$ is non-zero everywhere, it will in fact always be equal to the constant $1$, making the condition easier to check in examples. The key idea is to extend the PLAS over the complex numbers, and show that the map $\mu_y$ remains bijective over the complex numbers. For this, we use the one-to-one correspondence between simply transitive actions and the map $\mu_y$ developed in the previous section. Note that the arguments presented below work in the more general case of field extensions $F \subset E$ of characteristic $0$. However, as the underlying results are only proved over the real numbers, we present them for the field extension $\RR \subset \CC$ to avoid reproving all results in the literature.

\subsection{Complex NIL-affine actions}

Let $\rho: G \to \Aff(H)$ be a NIL-affine action. In this subsection, we assume that the action $\rho$ is effective, so that $G$ can be identified with a subgroup of $\Aff(H)$. In particular, as $G$ is connected, it is completely described by its Lie algebra $\varphi(\ggo) \subset \aff(\hgo)$.

Note that if $H$ is nilpotent, then $\Aff(H)$ is a real algebraic group, i.e.~the real points of an algebraic group over the complex numbers, where $H$ is a unipotent algebraic group, see \cite[Section 2.1.]{DerOri21}. In fact, this allows us to consider the unipotent complex Lie group $H^\CC$ and the complex algebraic group $\Aff(H^\CC) = H^\CC \rtimes \Aut(H^\CC)$, where the subgroup of real points is given by $\Aff(H)$. The complex Lie group $G^\CC$ is then defined as the subgroup corresponding to the complex subalgebra $\CC \varphi(\ggo)$. 

In this way, every (effective) action $\rho: G \to \Aff(H)$ induces a new action $\rho^\CC: G^\CC \to \Aff(H^\CC)$, where $\rho(G)$ is a subgroup of the real points $G^\RR$ of $G^\CC \subset \Aff(H^\CC)$. In general, the group $G^\RR$ can be larger than $\rho(G)$. In this section we will show that this extension preserves simply transitive actions.

\begin{theorem}
\label{thm:C}
Let $\rho: G \to \Aff(H)$ be an effective NIL-affine action. The action $\rho$ is simply transitive if and only if $\rho^\CC$ is simply transitive.
\end{theorem}

As a first step, we observe that if $\rho^\CC$ is simply transitive, then also the original action $\rho$ is simply transitive. 

\begin{proposition}
Let $\rho: G \to \Aff(H)$ be an effective NIL-affine action such that the action $\rho^\CC$ is simply transitive, then $\rho$ is also simply transitive.
\end{proposition}

\begin{proof}
It is clear that the restriction of a free action is again free. For transitivity, let $x, y \in H$ be arbitrary. Take $g \in G^\CC$ the unique element such that $g\cdot x = y$. By applying the complex conjugation map to this equation, note that $\overline{g} \cdot x = y$, and hence $\overline{g} = g$ by uniqueness. So in particular $g \in G^\RR$ lies in the real points, and thus the action of $G^\RR$ is transitive. In particular, $G^\RR$ acts simply transitively on the connected space $H$ and thus is connected. Hence $\rho(G) = G^\RR$ as connected Lie groups corresponding to the same subalgebra. We conclude that $G$ acts simply transitively as the action is effective.
\end{proof}

So the hard direction of the theorem is going from $\RR$ to $\CC$. As explained in \cite{DerOri21}, checking whether an action is simply transitive can be done by considering the real algebraic closure of the image $\rho(\ggo) \subset \aff(\hgo)$, which is a real algebraic Lie algebra. For the details on these Lie algebras, we refer to \cite{degr17-1,DerOri21}. In particular, the proof of the following result is in \cite[Theorem 3.4.]{DerOri21}.
\begin{theorem}
Let $G$ and $H$ be Lie groups with $G$ solvable, $H$ nilpotent and $\dim(G) = \dim(H)$. Let $\rho: G \to \Aff(H)$ be an effective NIL-affine action with corresponding map $\varphi: \ggo \to \aff(\hgo)$. Write $\mathfrak{u}$ for the ideal of nilpotent elements of the real closure $\overline{\varphi(\ggo)}$. The action $\rho$ is simply transitive if and only if the projection $p: \mathfrak{u} \to \hgo$ on the first component is bijective.
\end{theorem}
 However, we do need to reprove this result over the complex numbers, in particular the parts that rely on \cite{bdd09-1} that are worked out over $\RR$ only. For this, we adapt the proof of \cite[Lemma 4]{seg92-1} to our setting.

\begin{theorem}
Let $G^\CC$ and $H^\CC$ be complex Lie groups with $G^\CC$ solvable, $H^\CC$ nilpotent and $\dim(G^\CC) = \dim(H^\CC)$. Let $\rho^\CC: G^\CC \to \Aff(H^\CC)$ be a NIL-affine action with corresponding map $\varphi: \ggo^\CC \to \hgo^\CC$. Write $\mathfrak{u}^\CC$ for the ideal of nilpotent elements of the complex Zariski-closure $\overline{\varphi(\ggo^\CC)}$. The action $\rho^\CC$ is simply transitive if and only if the projection $p^\CC: \mathfrak{u}^\CC \to \hgo^\CC$ on the first component is bijective.\end{theorem}

\begin{proof}
We first prove the statement when $\ggo^\CC \subset \Aff(H^\CC)$ is unipotent itself. Note that one direction is clear then, because every simply transitive action leads to a bijection on the first component as explained in the preliminaries. For the other direction, assume that the projection on the first component is a bijection. Just as in the proof of Corollary \ref{cor:mu} for $y=0$, the derivative of the evaluation map in $e \in H$ is equal to the map $t$ and is hence a bijection. In particular, by \cite[AG 17.3]{bore69-1} the evaluation map is a dominant morphism and hence the orbits are Zariski-dense in $H^\CC$. As the orbits of a unipotent action are also Zariski-closed by \cite[Proposition 4.10.]{bore69-1}, the action must be transitive. However, the assumptions on the dimension show that stabilizers must be zero-dimensional and hence trivial in a unipotent group that is automatically torsion-free. We conclude that if $G^\CC$ is unipotent, the theorem holds.

For the general case, assume that $\mathfrak{u}^\CC$ satisfies the conditions of the theorem. The Lie algebra $\mathfrak{u}^\CC$ corresponds to the unipotent radical $U_G^\CC$ of the algebraic closure of $\overline{\rho(G^\CC)}$. So the condition of the theorem is equivalent to the fact that $U_G^\CC$ acts simply transitively on $H^\CC$.

If $U_G^\CC$ acts simply transitively, then we can proceed exactly as in \cite[Theorem 3.3.]{DerOri21} to show that the action of $G^\CC$ itself is simply transitive, as the proof uses no properties of the field under consideration. For the other direction, note that $\overline{\rho^\CC(G^\CC)}$ can be written as $U_G^\CC T$ with $T$ a maximal torus. As every maximal torus $T$ has a fixed point by \cite[Lemma 5.3.]{dere19-1}, the action of $U_G^\CC$ on $H^\CC$ must be transitive. As $\dim(U_G^\CC) \leq \dim(G^\CC) = \dim(H^\CC)$ by \cite[Theorem 3.1.]{DerOri21}, just as in the first part of the proof, the stabilizers must have dimension $0$ and thus be trivial. In particular, the action of $U_G^\CC$ is free and hence simply transitive. 
\end{proof}

This allows us to prove our main theorem of this subsection, similarly as the result in \cite{seg92-1}.

\begin{proof}[Proof of Theorem \ref{thm:C}]
We have to show that if the action $\rho$ is simply transitive, then the action $\rho^\CC$ is simply transitive. Note that the complex Zariski-closures of $\ggo$ and $\ggo^\CC = \CC \ggo$ are equal, and hence $\mathfrak{u}^\CC = \CC \mathfrak{u}$. In particular the extension of $p$ over the complex numbers forms the projection of $\mathfrak{u}^\CC$ on the first component. This map is bijective if and only if $p$ is. 
\end{proof}

\subsection{Characterizing completeness}

Let $\cdot$ be a PLAS on a pair $(\ggo,\hgo)$ over the field $\RR$, given by a homomorphism $L: \ggo \to \Der(\hgo)$ satisfying the conditions mentioned before. As explained in the preliminaries, this induces an effective NIL-affine action $\rho: G \to \Aff(H)$ via the subalgebra $\ggo = \{(x,L_x) \mid x \in V\} \subset \aff(\hgo)$. The extended PLAS $\cdot^\CC$ then corresponds to the Lie algebra $\{(x,L_x^\CC) \mid x \in V^\CC \} = \ggo^\CC$, and hence induces the action of $G^\CC$ on $H^\CC$. The maps $\mu^\CC_y$ are then the ones corresponding to the extended PLAS.

As a consequence of the previous, we have the following. 
\begin{corollary}
\label{cor:tomain}
  Let $\cdot$ be a PLAS on the pair of real Lie algebras $(\ggo,\hgo)$ with $\hgo$ nilpotent. The map $\mu_y$ is a bijection for every $y \in V$ if and only if $\mu^\CC_y$ is a bijection for every $y \in V^\CC$.
\end{corollary}

\begin{proof}
The map $\mu_y$ is a bijection if and only if the action is simply transitive by Theorem \ref{thm:bijection}. The same statement holds for $\mu_y^\CC$ as mentioned before the proof. Hence the equivalence of Theorem \ref{thm:C} leads to the statement.
\end{proof}

This immediately leads to the main theorem:

\begin{proof}[Proof of Theorem \ref{maintheorem}]
Note that any non-constant polynomial over an algebraically closed field has zeroes, showing that $\mu_y^\CC$ is a bijection if and only if $\det(\mu_y^\CC)$ is a non-zero constant. However, as $\det_\mu(0) = \det(\mu_0) = \det(\id_V) = 1$, so if $\det_\mu^\CC$ is constant, it must be equal to $1$. The statement now follows immediately from Corollary \ref{cor:tomain}, as $\mu_y$ is bijective for all $y \in V$ if and only if $\det_\mu^\CC(y) \neq 0$ for all $y \in V^\CC$.
\end{proof}

\subsection{The $2$-step nilpotent case}

Finally, we apply the results of this section to show that our new definition of completeness for general nilpotent Lie algebras $\hgo$ implies the previously known definitions for $\hgo$ at most $2$-step nilpotent.

\begin{proposition}
If $\hgo$ is $2$-step nilpotent, then a PLAS on $(\ggo,\hgo)$ is complete if and only if
\[
K_y:=R_y-\frac{1}{2}\ad_y^\hgo=\mu_y-\id
\]
is nilpotent for every $y\in V$.
\end{proposition}

\begin{proof}
If $K_y$ is nilpotent, then all its eigenvalues are zero, and hence
$\det(\mu_y)=\det(\id+K_y)=1$ for every $y\in V$. Thus the PLAS is complete.

Conversely, assume that the PLAS is complete and fix $y\in V$. Since $K_y$ depends linearly on $y$, we have $K_{ty}=tK_y$ for every scalar $t$. Completeness therefore implies
\[
\det(\id+tK_y)=\det(\mu_{ty})=1
\]
for every $t$. Hence the characteristic polynomial of $K_y$ is $\det(X \id - K_y) = X^{\dim V}$, so $K_y$ is nilpotent.
\end{proof}
A crucial ingredient is the fact that $\mu_y - \id$ is linear in $y$, which is no longer true if $\hgo$ is $3$-step nilpotent. We elaborate this in Example \ref{3-step example}.

Note that there is no immediate equivalence with the other notion of completeness when both $\ggo$ and $\hgo$ are nilpotent. Indeed, \cite{bdd09-1} shows that the PLAS is complete if and only if $L_x$ is nilpotent for all $x$. It is unclear how to relate this to our main result using the determinant by not using the equivalence to simply transitive actions, see Question \ref{ques-equiv}.

\section{Examples}\label{sec:examples}

\subsection{Applying the determinant criterion}
We begin with two examples illustrating the determinant criterion.
The first detects a non-complete PLAS easily through a non-constant
determinant. The second shows that the quadratic Bernoulli term
is essential for completeness, that is, 
$\id+R_y-\frac12\ad_y^\hgo$ is not nilpotent.

\begin{example}
As illustrated before, not every PLAS determines a simply transitive action. We present here a $4$-dimensional example illustrating how the criterion can be applied. Let $V$ be a vector space spanned by the vectors $e_1, \ldots, e_4$. Consider the Lie algebras $\ggo$ and $\hgo$ on $V$ defined as 
	
	\begin{align*}
	[e_1,e_3]_\ggo &= e_3       &[e_1,e_2]_\hgo= e_3\\
	[e_1,e_4]_\ggo &= 2 e_4 &[e_1,e_3]_\hgo= e_4.
		\end{align*}
		
		Note that the Lie algebra $\ggo$ is a product of a $3$-dimensional almost abelian Lie algebra with $\mathbb R$, and $\hgo=\mathfrak n_4$ is the filiform Lie algebra in dimension $4$, which is $3$-step nilpotent. Let $\cdot: V \times V \to V$ be the PLAS given by $(a,b,c,d) \cdot(x,y,z,w) = (ax,0,-ay + az, -az + 2aw)$. It is easy to check that this forms indeed a PLAS on the pair $(\ggo,\hgo)$. For $v=v_1e_1+\cdots+v_4e_4$, the operator
        \[
        \mu_v=\id+R_v-\frac12\ad_v^\hgo
        +\frac1{12}(\ad_v^\hgo)^2
        \]
        is lower triangular with diagonal entries $1,1,1$ and $1 + v_1$.
        Thus $\det(\mu_v)=1+v_1$ which is non-constant, and hence the corresponding PLAS is not complete.
\end{example}

\begin{example}\label{3-step example}
The following example originates from the previous paper \cite{DerOri21} and shows that the $2$-step criterion is insufficient at higher nilpotency steps and that the additional terms in $\mu_y$ are necessary.
Take $\ggo=\mathfrak r_{4,-1/2,1/2}$ and $\hgo=\ngo_4$. 

Using \cite{DerOri21} we know that there exists a simply transitive NIL-affine action from $G$ on $H$. Moreover, we can construct an embedding from $\varphi: \ggo \to \aff(\hgo)$ by
	$$(x_1,x_2,x_3,x_4)\to\left( (x_3,x_2,x_4,x_1),\begin{pmatrix}
	-\frac{x_1}2&0&0&0\\
	0&x_1&0&0\\
	0&-x_3&\frac{x_1}2&0\\
	0&0&-x_3&0
\end{pmatrix}\right)$$
which induces such a simply transitive NIL-affine action from $G$ on $H$.
Then, the left multiplications of the PLAS are given by 

$$L_x=D(t^{-1}(x)) = \begin{pmatrix}
	-\frac12x_4&0&0&0\\
	0&x_4&0&0\\
	0&-x_1&\frac12x_4&0\\
	0&0&-x_1&0
\end{pmatrix},$$
therefore the right multiplications are given by
$$R_y=\begin{pmatrix}
	0&0&0&-\frac12y_1\\
	0&0&0&y_2\\
	-y_2&0&0&\frac12 y_3\\
	-y_3&0&0&0
\end{pmatrix}.$$
Note that $R_y$ are not nilpotent for all $y$. 
Moreover, $\ad_y^\hgo=\begin{pmatrix}
	0&0&0&0\\
	0&0&0&0\\
	-y_2&y_1&0&0\\
	-y_3&0&y_1&0
\end{pmatrix},$ and then we can check that $$R_y-\frac12\ad^\hgo_y = \begin{pmatrix}
0&0&0&-\frac12y_1\\
0&0&0&y_2\\
-\frac12 y_2&-\frac12 y_1&0&\frac12 y_3\\
-\frac12y_3&0&-\frac12y_1&0
\end{pmatrix}$$ are not nilpotent for all $y$, since $\frac12(y_1^2y_2)^{1/3}$ is an eigenvalue. Moreover, $\det(\id + R_y-\frac12\ad^\hgo_y) = 1 + \frac{1}{8} y_1^2 y_2$ which is non-constant and has zeroes.

On the other hand, $$\mu_y=\id + R_y-\frac12\ad^\hgo_y + \frac{1}{12}(\ad^\hgo_y)^2=\begin{pmatrix}
1&0&0&-\frac12y_1\\
0&1&0&y_2\\
-\frac12 y_2&-\frac12 y_1&1&\frac12 y_3\\
-\frac12y_3-\frac{1}{12}y_1y_2&\frac{1}{12}y_1^2&-\frac12y_1&1
\end{pmatrix}$$ satisfies $\det \mu_y=1$. Note also that $R_y-\frac12\ad^\hgo_y + \frac{1}{12}(\ad^\hgo_y)^2$ is not linear in $y$, and this is the key factor for deducing from the determinant that certain maps are nilpotent.
\end{example} 

\subsection{Complete structures in dimension four}

We now apply the criterion systematically to the pairs
$(\ggo,\ngo_4)$ admitting a simply transitive NIL-affine action,
as determined in \cite{DerOri21}. For each pair, we exhibit a
complete PLAS and compute the associated operators. Note that the method is more straightforward than the one presented in \cite{DerOri21}, where these examples needed  the computation of the semisimple splitting.

The tables list the Lie brackets of $\ggo$, the corresponding
embeddings into $\aff(\ngo_4)$, and the matrices $L_x$, $R_y$
and $\mu_y$. Together with the $2$-step nilpotent cases treated in \cite{DerOri25},
this completes the existence picture in dimension four.

\begin{table}[h]
	\def\arraystretch{1.5}
	\centering
	\begin{tabular}{l|c}
		$\ggo$ & Lie bracket on basis \\
		\hline
%
%
%
%
%
%
%
%
%
%
%
%
		
		$\mathfrak r_4$  & $[e_1, e_2] = e_2$, $[e_1, e_3] = e_2 + e_3$, $[e_1, e_4] = e_3 + e_4$ \\
		
		\hline
		
		$\mathfrak r_{4,\lambda}$  & $[e_1, e_2] = e_2$, $[e_1, e_3] = \lambda e_3$, $[e_1, e_4] = e_3 + \lambda e_4$ \\
		
		\hline
		
		$\mathfrak r_{4,\mu,\lambda}$ & $[e_1, e_2] = e_2$, $[e_1, e_3] = \mu e_3$, $[e_1, e_4] = \lambda e_4$, $\mu\lambda\neq0$, $-1 < \mu \leq \lambda \leq 1$ or $-1=\mu\leq \lambda<0$ \\
		
		\hline
		
%
%
%
		
		$\mathfrak d_{4,\lambda}$ & $[e_1, e_2] = \lambda e_2$, $[e_1, e_3] =(1-\lambda) e_3$, $[e_1, e_4] = e_4$, $[e_2, e_3] = e_4$, $\lambda\geq \frac12$ \\
		
		\hline
		
%
		
		$\mathfrak h_{4}$ & $[e_1, e_2] = e_2$, $[e_1, e_3] = e_2+e_3$, $[e_1, e_4] = 2e_4$, $[e_2, e_3] = e_4$\\
		
		\hline
	\end{tabular} 
    \caption{Some $4$-dimensional solvable non-abelian Lie algebras }
    \label{tab:dim 4 LA notation}
\end{table}

{\tiny
	\begin{table}
		\begin{tabular}{|c|c|}
			\hline
			$\ggo$ & embedding \\
			\hline
$\mathfrak r_{4,-1/2,1/2}$ & 
$(x_3,x_2,x_4,x_1),\begin{pmatrix}
	-\frac{x_1}2&0&0&0\\
	0&x_1&0&0\\
	0&-x_3&\frac{x_1}2&0\\
	0&0&-x_3&0
\end{pmatrix}$             
\\\hline

$\mathfrak r_{4,-1,-1}$ & 
$(x_3,x_2,x_1,x_4),\begin{pmatrix}
	-x_1&0&0&0\\
	0&x_1&0&0\\
	0&-x_3&0&0\\
	0&0&-x_3&-x_1
\end{pmatrix}$ 
\\\hline

$\mathfrak r_{4,1/2,1/2}$ &
$(x_3,x_1,x_4,x_2),\begin{pmatrix}
	\frac{x_1}{2}&0&0&0\\
	0&0&0&0\\
	0&-x_3&\frac{x_1}{2}&0\\
	0&0&-x_3&x_1
\end{pmatrix}$
\\\hline

$\mathfrak r_{4,1,1}$ &
$(x_1,x_2,x_3,x_4),\begin{pmatrix}
	0&0&0&0\\
	0&x_1&0&0\\
	0&-x_1&x_1&0\\
	0&0&-x_1&x_1
\end{pmatrix}$
\\\hline

$\mathfrak r_{4,-1}$ &
$(x_4,x_2,x_1,x_3),\begin{pmatrix}
	-x_1&0&0&0\\
	0&x_1&0&0\\
	0&-x_4&0&0\\
	x_1&0&-x_4&-x_1
\end{pmatrix}$
\\\hline

$\mathfrak r_{4,1}$ &
$(x_1,x_2,x_4,x_3),\begin{pmatrix}
	0&0&0&0\\
	0&x_1&0&0\\
	x_2&0&x_1&0\\
	0&0&0&x_1
\end{pmatrix}$
\\\hline

$\mathfrak r_{4,\frac12}$ &
$(x_4,x_1,x_3,x_2),\begin{pmatrix}
	\frac{x_1}{2}&0&0&0\\
	0&0&0&0\\
	cx_1&(c-2)x_4&\frac{x_1}{2}&0\\
	(c-1)x_3&0&(c-2)x_4&x_1
\end{pmatrix}$
\\\hline

$\mathfrak d_{4,\frac12}$ &
$(x_2,x_1,x_3,x_4),\begin{pmatrix}
	\frac{x_1}{2}&0&0&0\\
	0&0&0&0\\
	0&-x_2&\frac{x_1}{2}&0\\
	-x_3&0&-x_2&x_1
\end{pmatrix}$
\\\hline

$\mathfrak d_{4,2}$ &
$(x_3,x_2,x_4,x_1),\begin{pmatrix}
	-x_1&0&0&0\\
	0&2x_1&0&0\\
	cx_2&(c-2)x_3&x_1&0\\
	(c-1)x_4&0&(c-2)x_3&0
\end{pmatrix}$
\\\hline

$\mathfrak r_{4}$ &
$(x_1,x_4,x_3,x_2),\begin{pmatrix}
	0&0&0&0\\
	0&x_1&0&0\\
	0&0&x_1&0\\
	0&0&0&x_1
\end{pmatrix}$
\\\hline

$\mathfrak h_{4}$ &
$(x_3,x_1,-x_2,x_4),\begin{pmatrix}
	x_1&0&0&0\\
	0&0&0&0\\
	0&0&x_1&0\\
	0&0&0&2x_1
\end{pmatrix}$
\\\hline
		\end{tabular}
		\caption{Embeddings in dimension $4$, the number $c \in \RR$ satisfies $c^2-c-1=0$}\label{embeddings}
	\end{table}\label{table: dim4 embeddings}
}            

We now display the left and right multiplication operators for the examples in Table \ref{embeddings}. The last column records $\mu_y$ and makes the completeness test $\det(\mu_y)=1$ explicit in every case.

{\tiny
	\begin{table}
		\scalebox{.75}{
		\begin{tabular}{|c|c|c|c|}
			\hline
			$\ggo$ & $L_x=D(t^{-1}(x))$ & $R_y$ & $\mu_y$ \\
			\hline
            
$\mathfrak r_{4,-\frac12,\frac12}$ &
$\begin{pmatrix}
	-\frac12x_4&0&0&0\\
	0&x_4&0&0\\
	0&-x_1&\frac12x_4&0\\
	0&0&-x_1&0
\end{pmatrix}$ &
$\begin{pmatrix}
	0&0&0&-\frac12y_1\\
	0&0&0&y_2\\
	-y_2&0&0&\frac12 y_3\\
	-y_3&0&0&0
\end{pmatrix}$ &
$\begin{pmatrix}
1&0&0&-\frac12y_1\\
0&1&0&y_2\\
-\frac12 y_2&-\frac12 y_1&1&\frac12 y_3\\
-\frac12y_3-\frac{1}{12}y_1y_2&\frac{1}{12}y_1^2&-\frac12y_1&1
\end{pmatrix}$
\\\hline

$\mathfrak r_{4,-1,-1}$ &
$\begin{pmatrix}
	-x_3&0&0&0\\
	0&x_3&0&0\\
	0&-x_1&0&0\\
	0&0&-x_1&-x_3
\end{pmatrix}$ &
$\begin{pmatrix}
	0&0&-y_1&0\\
	0&0&y_2&0\\
	-y_2&0&0&0\\
	-y_3&0&-y_4&0
\end{pmatrix}$ &
$\begin{pmatrix}
1&0&-y_1&0\\
0&1&y_2&0\\
-\frac12 y_2&-\frac12 y_1&1&0\\
-\frac12y_3-\frac{1}{12}y_1y_2&\frac{1}{12}y_1^2&-y_4-\frac12y_1&1
\end{pmatrix}$
\\\hline

$\mathfrak r_{4,\frac12,\frac12}$ &
$\begin{pmatrix}
	\frac{x_2}{2}&0&0&0\\
	0&0&0&0\\
	0&-x_1&\frac{x_2}{2}&0\\
	0&0&-x_1&x_2
\end{pmatrix}$ &
$\begin{pmatrix}
	0&\frac12 y_1&0&0\\
	0&0&0&0\\
	-y_2&\frac12 y_3&0&0\\
	-y_3&y_4&0&0
\end{pmatrix}$ &
$\begin{pmatrix}
1&\frac12y_1&0&0\\
0&1&0&0\\
-\frac12 y_2&\frac12 y_3-\frac12 y_1&1&0\\
-\frac12y_3-\frac{1}{12}y_1y_2&y_4+\frac{1}{12}y_1^2&-\frac12y_1&1
\end{pmatrix}$
\\\hline

$\mathfrak r_{4,1,1}$ &
$\begin{pmatrix}
	0&0&0&0\\
	0&x_1&0&0\\
	0&-x_1&x_1&0\\
	0&0&-x_1&x_1
\end{pmatrix}$ &
$\begin{pmatrix}
	0&0&0&0\\
	y_2&0&0&0\\
	-y_2+y_3&0&0&0\\
	-y_3+y_4&0&0&0
\end{pmatrix}$ &
$\begin{pmatrix}
1&0&0&0\\
y_2&1&0&0\\
-\frac12 y_2+y_3&-\frac12 y_1&1&0\\
-\frac12y_3+y_4-\frac{1}{12}y_1y_2&\frac{1}{12}y_1^2&-\frac12y_1&1
\end{pmatrix}$
\\\hline

$\mathfrak r_{4,-1}$ &
$\begin{pmatrix}
	-x_3&0&0&0\\
	0&x_3&0&0\\
	0&-x_1&0&0\\
	x_3&0&-x_1&-x_3
\end{pmatrix}$ &
$\begin{pmatrix}
	0&0&-y_1&0\\
	0&0&y_2&0\\
	-y_2&0&0&0\\
	-y_3&0&y_1-y_4&0
\end{pmatrix}$ &
$\begin{pmatrix}
1&0&-y_1&0\\
0&1&y_2&0\\
-\frac12 y_2&-\frac12 y_1&1&0\\
-\frac12y_3-\frac{1}{12}y_1y_2&\frac{1}{12}y_1^2&\frac12y_1-y_4&1
\end{pmatrix}$
\\\hline

$\mathfrak r_{4,\frac12}$ &
$\begin{pmatrix}
	\frac{x_2}{2}&0&0&0\\
	0&0&0&0\\
	cx_2&(c-2)x_1&\frac{x_2}{2}&0\\
	(c-1)x_3&0&(c-2)x_1&x_2
\end{pmatrix}$ &
$\begin{pmatrix}
	0&\frac{y_1}{2}&0&0\\
	0&0&0&0\\
	(c-2)y_2&cy_1+\frac{y_3}{2}&0&0\\ 
	(c-2)y_3&y_4&(c-1)y_1&0
\end{pmatrix}$ &
$\begin{pmatrix}
1&\frac12y_1&0&0\\
0&1&0&0\\
(c-\frac32)y_2&(c-\frac12)y_1+\frac12y_3&1&0\\
(c-\frac32)y_3-\frac{1}{12}y_1y_2&y_4+\frac{1}{12}y_1^2&(c-\frac32)y_1&1
\end{pmatrix}$
\\\hline

$\mathfrak r_{4,1}$ &
$\begin{pmatrix}
	0&0&0&0\\
	0&x_1&0&0\\
	x_2&0&x_1&0\\
	0&0&0&x_1
\end{pmatrix}$ &
$\begin{pmatrix}
	0&0&0&0\\
	y_2&0&0&0\\
	y_3&y_1&0&0\\
	y_4&0&0&0
\end{pmatrix}$ &
$\begin{pmatrix}
1&0&0&0\\
y_2&1&0&0\\
y_3+\frac12y_2&\frac12y_1&1&0\\
y_4+\frac12y_3-\frac{1}{12}y_1y_2&\frac{1}{12}y_1^2&-\frac12y_1&1
\end{pmatrix}$
\\\hline

$\mathfrak d_{4,\frac12}$ &
$\begin{pmatrix}
	\frac{x_2}{2}&0&0&0\\
	0&0&0&0\\
	0&-x_1&\frac{x_2}{2}&0\\
	-x_3&0&-x_1&x_2
\end{pmatrix}$ &
$\begin{pmatrix}
	0&\frac12 y_1&0&0\\
	0&0&0&0\\
	-y_2&\frac12y_3&0&0\\
	-y_3&y_4&-y_1&0
\end{pmatrix}$ &
$\begin{pmatrix}
1&\frac12y_1&0&0\\
0&1&0&0\\
-\frac12 y_2&\frac12y_3-\frac12y_1&1&0\\
-\frac12y_3-\frac{1}{12}y_1y_2&y_4+\frac{1}{12}y_1^2&-\frac32y_1&1
\end{pmatrix}$
\\\hline

$\mathfrak d_{4,2}$ &
$\begin{pmatrix}
	-x_4&0&0&0\\
	0&2x_4&0&0\\
	cx_2&(c-2)x_1&x_4&0\\
	(c-1)x_3&0&(c-2)x_1&0
\end{pmatrix}$ &
$\begin{pmatrix}
	0&0&0&-y_1\\
	0&0&0&2y_2\\
	(c-2)y_2&cy_1&0&y_3\\
	(c-2)y_3&0&(c-1)y_1&0
\end{pmatrix}$ &
$\begin{pmatrix}
1&0&0&-y_1\\
0&1&0&2y_2\\
(c-\frac32)y_2&(c-\frac12)y_1&1&y_3\\
(c-\frac32)y_3-\frac{1}{12}y_1y_2&\frac{1}{12}y_1^2&(c-\frac32)y_1&1
\end{pmatrix}$
\\\hline

$\mathfrak r_{4}$ &
$\begin{pmatrix}
    0&0&0&0\\
	0&x_1&0&0\\
	0&0&x_1&0\\
	0&0&0&x_1
\end{pmatrix}$ &
$\begin{pmatrix}
	0&0&0&0\\
	y_2&0&0&0\\
	y_3&0&0&0\\
	y_4&0&0&0
\end{pmatrix}$ &
$\begin{pmatrix}
1&0&0&0\\
y_2&1&0&0\\
y_3+\frac12y_2&-\frac12y_1&1&0\\
y_4+\frac12y_3-\frac{1}{12}y_1y_2&\frac{1}{12}y_1^2&-\frac12y_1&1
\end{pmatrix}$
\\\hline

$\mathfrak h_{4}$ &
$\begin{pmatrix}
	x_2&0&0&0\\
	0&0&0&0\\
	0&0&x_2&0\\
	0&0&0&2x_2
\end{pmatrix}$ &
$\begin{pmatrix}
	0&y_1&0&0\\
	0&0&0&0\\
	0&y_3&0&0\\
	0&2y_4&0&0
\end{pmatrix}$ &
$\begin{pmatrix}
1&y_1&0&0\\
0&1&0&0\\
\frac12y_2&y_3-\frac12y_1&1&0\\
\frac12y_3-\frac{1}{12}y_1y_2&2y_4+\frac{1}{12}y_1^2&-\frac12y_1&1
\end{pmatrix}$
\\\hline

		\end{tabular}
	}
		\caption{Complete PLAS in dimension $4$, where the number $c \in \RR$ satisfies $c^2-c-1=0$.}\label{table: dim4 mu_y}
	
	\end{table}

}

\subsection{Examples of nilpotency class four}

So far, every example used a Lie algebra $\hgo$ of nilpotency step at most $3$. 
The next two examples consider $L_5$ and $Q_5$, which are, up to
isomorphism, the only five-dimensional nilpotent Lie algebras of
nilpotency class four. Since $B_3=0$, the expression for $\mu_y$
still contains only the linear and quadratic Bernoulli terms.

\begin{example}
Let $L_5$ be a $4$-step nilpotent Lie algebra given by the following Lie brackets: 
	\begin{align*}
	[e_1,e_2]_\hgo &= e_3  & [e_1,e_3]_\hgo &= e_4 &   
	[e_1,e_4]_\hgo &= e_5.
		\end{align*}
Let $\ggo=\RR\ltimes_M\RR^4$ be the Lie algebra with 

$$M=\begin{pmatrix}
	1&0&0&0\\
	1&1&0&0\\
	0&1&1&0\\
	0&0&1&1
\end{pmatrix}$$
There is an embedding from $\ggo$ to $\aff(L_5)$ given by
$$(x_1,x_2,x_3,x_4,x_5)\to\left((x_1,x_2,x_3,x_4,x_5),\begin{pmatrix}
	0&0&0&0&0\\
	0&x_1&0&0&0\\
	0&0&x_1&0&0\\
	0&0&0&x_1&0\\
    0&0&0&0&x_1
\end{pmatrix}\right)$$
The PLAS determined by the above action is computed using Equation \eqref{eq:L}, therefore the left and right multiplication are given by 
\begin{align*}
L_x=&\begin{pmatrix}
	0&0&0&0&0\\
	0&x_1&0&0&0\\
	0&0&x_1&0&0\\
	0&0&0&x_1&0\\
    0&0&0&0&x_1
\end{pmatrix} & 
R_y=&\begin{pmatrix}
	0&0&0&0&0\\
	y_2&0&0&0&0\\
	y_3&0&0&0&0\\
	y_4&0&0&0&0\\
    y_5&0&0&0&0
\end{pmatrix}.
		\end{align*}
On the other hand, 
$\ad^{L_5}_y=\begin{pmatrix}
	0&0&0&0&0\\
	0&0&0&0&0\\
	-y_2&y_1&0&0&0\\
	-y_3&0&y_1&0&0\\
    -y_4&0&0&y_1&0
\end{pmatrix}$, therefore, to determine whether the action is simply transitive, we can easily compute $\mu_y$ and its determinant. Indeed, 
$R_y-\frac12\ad_y^{L_5} + \frac{1}{12}(\ad_y^{L_5})^2$ is strictly lower triangular, and then $\mu_y=\id + R_y-\frac12\ad_y^{L_5} + \frac{1}{12}(\ad_y^{L_5})^2$ has determinant $1$.
\end{example}

\begin{example}
We now give a similar example for the other $4$-step nilpotent Lie algebra in dimension $5$, which we denote by $Q_5$ and has Lie brackets, in the basis $\{e_1,e_2,e_3,e_4,e_5\}$, by:
\begin{align*}
	[e_1,e_2]_\hgo &= e_3, &
	[e_1,e_3]_\hgo &= e_4, &
	[e_1,e_4]_\hgo &= e_5, &
	[e_2,e_3]_\hgo &= e_5.
\end{align*}
Consider the embedding into $\aff(Q_5)$ given by
\[
(x_1,x_2,x_3,x_4,x_5)\longmapsto
\left((x_1,x_2,x_3,x_4,x_5),
x_1\ad_{e_1}^{Q_5}\right),
\]
where
\[
\ad_{e_1}^{Q_5}=
\begin{pmatrix}
	0&0&0&0&0\\
	0&0&0&0&0\\
	0&1&0&0&0\\
	0&0&1&0&0\\
	0&0&0&1&0
\end{pmatrix}.
\]
The induced Lie algebra $\ggo$ has non-zero brackets
\[
[e_1,e_2]_\ggo=2e_3,\qquad
[e_1,e_3]_\ggo=2e_4,\qquad
[e_1,e_4]_\ggo=2e_5,\qquad
[e_2,e_3]_\ggo=e_5.
\]
The PLAS determined by this action is computed using Equation \eqref{eq:L}. Hence its left and right multiplication operators are
\[
L_x=
\begin{pmatrix}
	0&0&0&0&0\\
	0&0&0&0&0\\
	0&x_1&0&0&0\\
	0&0&x_1&0&0\\
	0&0&0&x_1&0
\end{pmatrix},
\qquad
R_y=
\begin{pmatrix}
	0&0&0&0&0\\
	0&0&0&0&0\\
	y_2&0&0&0&0\\
	y_3&0&0&0&0\\
	y_4&0&0&0&0
\end{pmatrix}.
\]
On the other hand,
\[
\ad_y^{Q_5}=
\begin{pmatrix}
	0&0&0&0&0\\
	0&0&0&0&0\\
	-y_2&y_1&0&0&0\\
	-y_3&0&y_1&0&0\\
	-y_4&-y_3&y_2&y_1&0
\end{pmatrix}.
\]
Therefore
\[
\mu_y=\id + R_y-\frac12\ad_y^{Q_5} + \frac{1}{12}(\ad_y^{Q_5})^2
\]
is the lower triangular matrix
\[
\begin{pmatrix}
1&0&0&0&0\\
0&1&0&0&0\\
\frac32y_2&-\frac12y_1&1&0&0\\
\frac32y_3-\frac{1}{12}y_1y_2&\frac{1}{12}y_1^2&-\frac12y_1&1&0\\
\frac32y_4-\frac{1}{12}(y_2^2+y_1y_3)&
\frac12y_3+\frac{1}{12}y_1y_2&
-\frac12y_2+\frac{1}{12}y_1^2&
-\frac12y_1&1
\end{pmatrix}.
\]
In particular, $\det(\mu_y)=1$ for every $y\in Q_5$, and hence the corresponding PLAS is complete.
\end{example}

\subsection{Complete and non-complete structures on the same pair}
The existence of a complete PLAS on a pair $(\ggo,\hgo)$ does not
imply that every PLAS on that pair is complete. We illustrate
this by giving two products on the same pair, one complete and
one non-complete, first with $\hgo$ abelian and then with
$\hgo=\ngo_4$.

\begin{example}
Let $V=\RR e_1\oplus \RR e_2$, let $\hgo$ be the abelian Lie algebra on $V$, and let $\ggo=\aff(\RR)$ be given by
\[
[e_1,e_2]_\ggo=e_2.
\]
We define two products on $V$. The first one is given by
\[
e_1\cdot e_2=e_2,
\qquad
e_i\cdot e_j=0 \quad \text{otherwise}.
\]
The second one is given by
\[
e_1\ast e_1=e_1,\qquad
e_1\ast e_2=e_2,
\qquad
e_i\ast e_j=0 \quad \text{otherwise}.
\]
Since $\hgo$ is abelian, the post-Lie identities reduce to
\[
x\cdot y-y\cdot x=[x,y]_\ggo,
\qquad
L_{[x,y]_\ggo}=[L_x,L_y],
\]
and similarly for $\ast$. It is immediate that both products define PLAS on the same pair $(\ggo,\hgo)$.

Let $y=a e_1+b e_2$. For the first product,
\[
R_y=
\begin{pmatrix}
0&0\\
b&0
\end{pmatrix},
\qquad
\mu_y=\id+R_y=
\begin{pmatrix}
1&0\\
b&1
\end{pmatrix},
\]
and therefore $\det(\mu_y)=1$ for all $y\in V$. Hence this PLAS is complete.

For the second product, we have
\[
R_y=
\begin{pmatrix}
a&0\\
b&0
\end{pmatrix},
\qquad
\mu_y=\id+R_y=
\begin{pmatrix}
1+a&0\\
b&1
\end{pmatrix}.
\]
Thus $\det(\mu_y)=1+a$, which vanishes for $y=-e_1$. Hence the second PLAS is not complete. This gives two PLAS on the same pair $(\ggo,\hgo)$, one complete and one non-complete.
\end{example}

\begin{example}
We now give a similar example using the pair $(\mathfrak r_{4,\frac12,\frac12},\ngo_4)$. 
Let $\hgo=\ngo_4$ be the $3$-step nilpotent Lie algebra with basis $\{e_1,e_2,e_3,e_4\}$ and non-zero brackets
\[
[e_1,e_2]_\hgo=e_3,\qquad [e_1,e_3]_\hgo=e_4.
\]
On the same vector space, let $\ggo$ be the Lie algebra with non-zero brackets
\[
[e_1,e_2]_\ggo=-\frac12 e_1,\qquad
[e_2,e_3]_\ggo=\frac12 e_3,\qquad
[e_2,e_4]_\ggo=e_4.
\]
Then $\ggo$ is isomorphic to $\mathfrak r_{4,\frac12,\frac12}$.

The row corresponding to $\mathfrak r_{4,\frac12,\frac12}$ in Table \ref{table: dim4 mu_y} gives a complete PLAS on this pair. 
Indeed, its left multiplications are
\[
L_x=
\begin{pmatrix}
	\frac{x_2}{2}&0&0&0\\
	0&0&0&0\\
	0&-x_1&\frac{x_2}{2}&0\\
	0&0&-x_1&x_2
\end{pmatrix},
\]
and the corresponding maps $\mu_y$ have determinant $1$ for every $y\in\hgo$.

On the other hand, the following left multiplications define another PLAS on the same pair:
\[
\widetilde L_x=
\begin{pmatrix}
	\frac{x_2}{2}&0&0&0\\
	0&\frac{x_2}{2}&0&0\\
	0&-x_1+\frac{x_3}{2}&x_2&0\\
	0&-2x_2+\frac{x_4}{2}&-x_1+\frac{x_3}{2}&\frac{3x_2}{2}
\end{pmatrix}.
\]
Equivalently, the only difference with the complete PLAS above is that we have changed the representation $L:\ggo\to\Der(\hgo)$. 
For this second PLAS, take $y=-2e_1-2e_2-2e_3-2e_4$. A direct computation gives
\[
\mu_y=
\begin{pmatrix}
1&-1&0&0\\
0&0&0&0\\
1&-1&0&0\\
\frac23&\frac43&0&0
\end{pmatrix},
\]
and hence $\det(\mu_y)=0$. Therefore this second PLAS is not complete. 
Thus the same pair $(\mathfrak r_{4,\frac12,\frac12},\ngo_4)$ admits both a complete and a non-complete PLAS.
\end{example}

\section{Questions}
\label{sec:questions}
As this paper fully characterizes completeness for PLAS, it translates the existence of simply transitive NIL-affine actions in a completely algebraic problem. This raises several purely algebraic questions, which we list here to foster further research on PLAS. 

\medskip

\paragraph{\textbf{Algebraic study of NIL-affine actions}} \

\noindent 
 First, it is unclear how the algebraic properties of the pair $(\ggo,\hgo)$ relate to completeness.
\begin{question}
Study complete PLAS on a pair of Lie algebras $(\ggo,\hgo)$ algebraically.
\end{question}
\noindent Examples of more concrete questions are for example if there exist algebraic properties of the product $\cdot$ or the Lie brackets that imply that a PLAS is automatically complete. How are the derived and lower central series of the Lie algebras $\ggo$ and $\hgo$ related to the (complete) PLAS? Do there exist a pair of Lie algebras $(\ggo,\hgo)$ such that every PLAS is automatically complete?

\medskip

\paragraph{\textbf{Different characterizations}} \

\noindent In Section \ref{sec:complex} we demonstrated how for $\hgo$ $2$-step nilpotent all known characterizations of completeness are equivalent in an algebraic way. For $\ggo$ nilpotent there is a different characterization due to \cite{bdd09-1}, namely by nilpotency of the left multiplication $L_x$. It is unclear at the moment how to show directly from the product $\cdot$ that this is equivalent to our characterization. 

\begin{question}\label{ques-equiv}
Can the equivalence between the known characterizations of completeness be proved using only the PLAS identities?
\end{question}

\noindent More specifically, completeness is interpreted in Theorem \ref{maintheorem} using the right multiplication, as was already clear from the work of \cite{kim86-1}. In \cite{seg92-1} it is shown how to relate the left and the right multiplication map, and in particular that one is nilpotent if and only if the other is. However, the argument only works for the case $\hgo$ abelian. It remains also open in general whether there exist nilpotent Lie algebras $\ggo$ and $\hgo$ carrying a PLAS such that $L_x$ is nilpotent for all $x \in V$, but $R_y$ is not nilpotent for some $y \in V$.

\medskip

\paragraph{\textbf{Completeness for other Lie algebras}} \

\noindent Finally, note that the Main Question has only been solved for the case where $\hgo$ is nilpotent, which automatically implies that $\ggo$ must be solvable. However, the general case, for example including solvable or semisimple Lie algebra $\hgo$ is completely open in the literature.  

\begin{question}
\label{ques-2}
Can completeness be characterized for general (non-nilpotent) Lie algebras $\hgo$?
\end{question}

In this respect, we want to mention the work on studying the existence of PLAS (not necessarily complete) depending on the properties of Lie algebras, as given for example in \cite{bdm24-1}.

	\section*{Statements and Declarations}

The authors have no conflicts of interest relevant to this article. During the preparation of this manuscript, the authors used ChatGPT-6 Astra for checking some computations in Section \ref{sec:examples} and proofreading. After using this tool, we reviewed and edited the content as needed and take full responsibility for its content. The first author thanks Arno Kuijlaars and Senne Trappeniers for useful discussions in the preparation of this manuscript.
The second author thanks KU Leuven for its hospitality during his visit in June 2026. 

\bibliographystyle{plain}
\bibliography{ref}

@article {bgn10-1,
   AUTHOR = {Bai, Chengming and Guo, Li and Ni, Xiang},
     TITLE = {Nonabelian generalized {L}ax pairs, the classical
              {Y}ang-{B}axter equation and {P}ost{L}ie algebras},
   JOURNAL = {Comm. Math. Phys.},
  FJOURNAL = {Communications in Mathematical Physics},
    VOLUME = {297},
      YEAR = {2010},
    NUMBER = {2},
     PAGES = {553--596},
      ISSN = {0010-3616,1432-0916},
   MRCLASS = {17B62 (16T25 37K10)},
  MRNUMBER = {2651910},
MRREVIEWER = {Alberto\ Medina},
       DOI = {10.1007/s00220-010-0998-7},
       URL = {https://doi.org/10.1007/s00220-010-0998-7},
}

@article {bdm24-1,
    AUTHOR = {Burde, Dietrich and Dekimpe, Karel and Monadjem, Mina},
     TITLE = {Post-{L}ie algebra structures for perfect {L}ie algebras},
   JOURNAL = {Comm. Algebra},
  FJOURNAL = {Communications in Algebra},
    VOLUME = {52},
      YEAR = {2024},
    NUMBER = {10},
     PAGES = {4255--4267},
      ISSN = {0092-7872,1532-4125},
   MRCLASS = {17B30 (17D25)},
  MRNUMBER = {4780133},
MRREVIEWER = {Xiaomin\ Tang},
       DOI = {10.1080/00927872.2024.2344638},
       URL = {https://doi.org/10.1080/00927872.2024.2344638},
}

@article {mkhl13-1,
    AUTHOR = {Munthe-Kaas, Hans Z. and Lundervold, Alexander},
     TITLE = {On post-{L}ie algebras, {L}ie-{B}utcher series and moving
              frames},
   JOURNAL = {Found. Comput. Math.},
  FJOURNAL = {Foundations of Computational Mathematics. The Journal of the
              Society for the Foundations of Computational Mathematics},
    VOLUME = {13},
      YEAR = {2013},
    NUMBER = {4},
     PAGES = {583--613},
      ISSN = {1615-3375,1615-3383},
   MRCLASS = {53A55 (17A30 65L99)},
  MRNUMBER = {3085679},
MRREVIEWER = {Fernando\ Casas},
       DOI = {10.1007/s10208-013-9167-7},
       URL = {https://doi.org/10.1007/s10208-013-9167-7},
}

@article{beno95-1,
	Author = {Benoist, Yves},
	Howpublished = {J. Differential Geom.},
	Journal = {J. Differential Geom.},
	Pages = {pp. 21-52},
	Title = {Une nilvari\'et\'e non affine.},
	Volume = {41},
	Year = {1995}}

@book {degr17-1,
	AUTHOR = {de Graaf, Willem Adriaan},
	TITLE = {Computation with linear algebraic groups},
	SERIES = {Monographs and Research Notes in Mathematics},
	PUBLISHER = {CRC Press, Boca Raton, FL},
	YEAR = {2017},
	PAGES = {xiv+327},
	ISBN = {978-1-4987-2290-2},
	MRCLASS = {22-02 (17B05 20G05)},
	MRNUMBER = {3675415},
	MRREVIEWER = {William M. McGovern},
	DOI = {10.1201/9781315120140},
	URL = {https://doi.org/10.1201/9781315120140},
}

@article {dere19-1,
    AUTHOR = {Der\'e, Jonas},
     TITLE = {Nil-affine crystallographic actions of virtually polycyclic
              groups},
   JOURNAL = {Transform. Groups},
  FJOURNAL = {Transformation Groups},
    VOLUME = {26},
      YEAR = {2021},
    NUMBER = {4},
     PAGES = {1217--1240},
      ISSN = {1083-4362,1531-586X},
   MRCLASS = {20H15 (22E25)},
  MRNUMBER = {4372944},
MRREVIEWER = {Andrzej\ Szczepa\'nski},
       DOI = {10.1007/s00031-021-09673-w},
       URL = {https://doi.org/10.1007/s00031-021-09673-w},
}

@incollection {bss90-1,
    AUTHOR = {Blum, L. and Shub, M. and Smale, S.},
     TITLE = {On a theory of computation over the real numbers: {NP}
              completeness, recursive functions and universal machines
              [{B}ull.\ {A}mer.\ {M}ath.\ {S}oc.\ ({N}.{S}.) {\bf 21}
              (1989), no.\ 1, 1--46; {MR}0974426 (90a:68022)]},
 BOOKTITLE = {Workshop on {D}ynamical {S}ystems ({T}rieste, 1988)},
    SERIES = {Pitman Res. Notes Math. Ser.},
    VOLUME = {221},
     PAGES = {23--52},
 PUBLISHER = {Longman Sci. Tech., Harlow},
      YEAR = {1990},
      ISBN = {0-582-05974-7},
   MRCLASS = {68Q10 (03D15 03D80 58F23 68Q15 68Q25)},
  MRNUMBER = {1096338},
}

@article {bgst24-1,
    AUTHOR = {Bai, Chengming and Guo, Li and Sheng, Yunhe and Tang, Rong},
     TITLE = {Post-groups, ({L}ie-){B}utcher groups and the {Y}ang-{B}axter
              equation},
   JOURNAL = {Math. Ann.},
  FJOURNAL = {Mathematische Annalen},
    VOLUME = {388},
      YEAR = {2024},
    NUMBER = {3},
     PAGES = {3127--3167},
      ISSN = {0025-5831,1432-1807},
   MRCLASS = {22E60 (16T05 16T25 17B38 18M60 65L99)},
  MRNUMBER = {4705761},
MRREVIEWER = {Leandro\ Vendramin},
       DOI = {10.1007/s00208-023-02592-z},
       URL = {https://doi.org/10.1007/s00208-023-02592-z},
}

@article {eflmmk15-1,
		AUTHOR = {Ebrahimi-Fard, Kurusch and Lundervold, Alexander and
		Mencattini, Igor and Munthe-Kaas, Hans Z.},
		TITLE = {Post-{L}ie algebras and isospectral flows},
		JOURNAL = {SIGMA Symmetry Integrability Geom. Methods Appl.},
		FJOURNAL = {SIGMA. Symmetry, Integrability and Geometry. Methods and
		Applications},
		VOLUME = {11},
		YEAR = {2015},
		PAGES = {Paper 093, 16},
		ISSN = {1815-0659},
		MRCLASS = {17B62 (37J35 70G65 70H06)},
		MRNUMBER = {3426055},
		MRREVIEWER = {Libor\ \v{S}nobl},
		DOI = {10.3842/SIGMA.2015.093},
		URL = {https://doi.org/10.3842/SIGMA.2015.093},
	}

@book {bore69-1,
		AUTHOR = {Borel, Armand},
		TITLE = {Linear algebraic groups},
		NOTE = {Notes taken by Hyman Bass},
		PUBLISHER = {W. A. Benjamin, Inc., New York-Amsterdam},
		YEAR = {1969},
		PAGES = {xi+398},
		MRCLASS = {14.50},
		MRNUMBER = {251042},
		MRREVIEWER = {F.\ D.\ Veldkamp},
	}

@article {bg95-1,
		AUTHOR = {Burde, D. and Grunewald, F.},
		TITLE = {Modules for certain {L}ie algebras of maximal class},
		JOURNAL = {J. Pure Appl. Algebra},
		FJOURNAL = {Journal of Pure and Applied Algebra},
		VOLUME = {99},
		YEAR = {1995},
		NUMBER = {3},
		PAGES = {239--254},
		ISSN = {0022-4049,1873-1376},
		MRCLASS = {17B30 (17B10)},
		MRNUMBER = {1332900},
		MRREVIEWER = {Roger\ Carles},
		DOI = {10.1016/0022-4049(94)00002-Z},
		URL = {https://doi.org/10.1016/0022-4049(94)00002-Z},
	}

@article {bdd09-1,
	AUTHOR = {Burde, Dietrich and Dekimpe, Karel and Deschamps, Sandra},
	TITLE = {Affine actions on nilpotent {L}ie groups},
	JOURNAL = {Forum Math.},
	FJOURNAL = {Forum Mathematicum},
	VOLUME = {21},
	YEAR = {2009},
	NUMBER = {5},
	PAGES = {921--934},
	ISSN = {0933-7741,1435-5337},
	MRCLASS = {22E25 (17B30)},
	MRNUMBER = {2560398},
	MRREVIEWER = {Chal\ Benson},
	DOI = {10.1515/FORUM.2009.045},
	URL = {https://doi.org/10.1515/FORUM.2009.045},
}

@article {bdv12-1,
	AUTHOR = {Burde, Dietrich and Dekimpe, Karel and Vercammen, Kim},
	TITLE = {Affine actions on {L}ie groups and post-{L}ie algebra
	structures},
	JOURNAL = {Linear Algebra Appl.},
	FJOURNAL = {Linear Algebra and its Applications},
	VOLUME = {437},
	YEAR = {2012},
	NUMBER = {5},
	PAGES = {1250--1263},
	ISSN = {0024-3795,1873-1856},
	MRCLASS = {17B30 (17D25)},
	MRNUMBER = {2942346},
	MRREVIEWER = {Vladimir\ V.\ Gorbatsevich},
	DOI = {10.1016/j.laa.2012.04.007},
	URL = {https://doi.org/10.1016/j.laa.2012.04.007},
}

@article {DerOri21,
	AUTHOR = {Der\'{e}, Jonas and Origlia, Marcos},
	TITLE = {Simply transitive {NIL}-affine actions of solvable {L}ie
	groups},
	JOURNAL = {Forum Math.},
	FJOURNAL = {Forum Mathematicum},
	VOLUME = {33},
	YEAR = {2021},
	NUMBER = {5},
	PAGES = {1349--1367},
	ISSN = {0933-7741,1435-5337},
	MRCLASS = {22E25 (17B30)},
	MRNUMBER = {4308623},
	MRREVIEWER = {Karel\ Dekimpe},
	DOI = {10.1515/forum-2020-0114},
	URL = {https://doi.org/10.1515/forum-2020-0114},
}

@article {DerOri25,
	AUTHOR = {Der\'{e}, Jonas and Origlia, Marcos},
	TITLE = {On post-Lie Algebra Structures Coming from Simply Transitive NIL-Affine Actions},
	JOURNAL = {Transformation Groups.},
	FJOURNAL = {Transformation Groups},
	VOLUME = {},
	YEAR = {2025},
	NUMBER = {},
	PAGES = {},
	ISSN = {},
	MRCLASS = {},
	MRNUMBER = {},
	MRREVIEWER = {},
	DOI = {10.1007/s00031-025-09906-2},
	URL = {https://doi.org/10.1007/s00031-025-09906-2},
}

@article {kim86-1,
	AUTHOR = {Kim, Hyuk},
	TITLE = {Complete left-invariant affine structures on nilpotent {L}ie
	groups},
	JOURNAL = {J. Differential Geom.},
	FJOURNAL = {Journal of Differential Geometry},
	VOLUME = {24},
	YEAR = {1986},
	NUMBER = {3},
	PAGES = {373--394},
	ISSN = {0022-040X,1945-743X},
	MRCLASS = {53C05 (22E25)},
	MRNUMBER = {868976},
	MRREVIEWER = {O.\ Kowalski},
	URL = {http://projecteuclid.org/euclid.jdg/1214440553},
}

@article {seg92-1,
	AUTHOR = {Segal, Dan},
	TITLE = {The structure of complete left-symmetric algebras},
	JOURNAL = {Math. Ann.},
	FJOURNAL = {Mathematische Annalen},
	VOLUME = {293},
	YEAR = {1992},
	NUMBER = {3},
	PAGES = {569--578},
	ISSN = {0025-5831,1432-1807},
	MRCLASS = {17B66 (22E60 53C05)},
	MRNUMBER = {1170527},
	MRREVIEWER = {Jos\'{e}\ Mar\'{\i}a\ Ancochea Berm\'{u}dez},
	DOI = {10.1007/BF01444735},
	URL = {https://doi.org/10.1007/BF01444735},
}

@article{miln77-1,
	Author = {Milnor, John},
	Journal = {Adv. Math.},
	Pages = {pp. 178-187},
	Title = {On fundamental groups of complete affinely flat manifolds},
	Volume = {25},
	Year = {1977}}

@article {vall7,
		AUTHOR = {Vallette, Bruno},
		TITLE = {Homology of generalized partition posets},
		JOURNAL = {J. Pure Appl. Algebra},
		FJOURNAL = {Journal of Pure and Applied Algebra},
		VOLUME = {208},
		YEAR = {2007},
		NUMBER = {2},
		PAGES = {699--725},
		ISSN = {0022-4049,1873-1376},
		MRCLASS = {18D50 (05E25 18G35 55U10)},
		MRNUMBER = {2277706},
		MRREVIEWER = {Mikael\ Vejdemo Johansson},
		DOI = {10.1016/j.jpaa.2006.03.012},
		URL = {https://doi.org/10.1016/j.jpaa.2006.03.012},
	}

\end{document}